\documentclass[pdflatex,sn-mathphys-num]{sn-jnl}
\usepackage{graphicx}%
\usepackage{multirow}%
\usepackage{amsmath,amssymb,amsfonts,mathtools}%
\usepackage{amsthm}%
\usepackage{mathrsfs}%
\usepackage[title]{appendix}%
\usepackage{xcolor}%
\usepackage{textcomp}%
\usepackage{manyfoot}%
\usepackage{booktabs}%
\usepackage{algorithm}%
\usepackage{algorithmicx}%
\usepackage{algpseudocode}%
\usepackage{listings}%
\usepackage{graphicx} % Required for inserting images
\usepackage{tikz}
\usepackage{float}
\usetikzlibrary{arrows.meta}
\usepackage{comment}

\theoremstyle{thmstyleone}%
\newtheorem{theorem}{Theorem}% 

\newtheorem{corollary}[theorem]{Corollary}
\newtheorem{definition}[theorem]{Definition}
\theoremstyle{thmstyletwo}%
\newtheorem{example}{Example}%
\newtheorem{remark}{Remark}%

\theoremstyle{thmstylethree}%

\begin{document}

\title{Eccentric Connectivity Index of the Lexicographic Product of Strongly Connected Digraphs}
%%=============================================================%%
%% GivenName	-> \fnm{Joergen W.}
%% Particle	-> \spfx{van der} -> surname prefix
%% FamilyName	-> \sur{Ploeg}
%% Suffix	-> \sfx{IV}
%% \author*[1,2]{\fnm{Joergen W.} \spfx{van der} \sur{Ploeg} 
%%  \sfx{IV}}\email{iauthor@gmail.com}
%%=============================================================%%

\author*[1]{\fnm{Vysakh} \sur{Chakooth}}\email{v2sakh@gmail.com}

\author[2,3]{\fnm{Prasanth} \sur{G. Narasimha-Shenoi}}\email{prasanthgns@gmail.com,prasanthgns@zohomail.in}
\equalcont{These authors contributed equally to this work.}

\affil*[1]{\orgdiv{Department of Mathematics}, \orgname{NSS College Ottappalam}, \orgaddress{\street{Palakkad},  \postcode{679103}, \state{Kerala}, \country{India}}}

\affil[2]{\orgdiv{Department of Mathematics}, \orgname{Government College Chittur}, \orgaddress{\street{Palakkad}, \postcode{678104}, \state{Kerala}, \country{India}}}

\affil[3]{\orgdiv{Department of Collegiate Education}, \orgname{Government of Kerala}, \orgaddress{\city{Thiruvananthapuram}, \postcode{695033}, \state{Kerala}, \country{India}}}

\abstract{
The \emph{eccentric connectivity index} of a digraph $D$ with respect to the metric maximum distance is defined by

$$
\xi^C(D)=\frac{1}{2}\sum_{u\in V(D)}
\bigl(d_u^+ + d_u^-\bigr)\,mecc(u),
$$
where
$
md(u,v)=\max\{\vec d(u,v),\vec d(v,u)\},
$
$d_u^+$ and $d_u^-$ denote the out-degree and in-degree of the vertex $u$, respectively, and $mecc(u)$ denotes its $m$-eccentricity. In this paper, we study the eccentric connectivity index of the lexicographic product of strongly connected digraphs. Using the degree and $m$-eccentricity of a vertex in the lexicographic product, expressions for its eccentric connectivity index are obtained in terms of parameters of the factor digraphs. In particular, a lower bound is obtained for the eccentric connectivity index of the lexicographic product, together with a characterization of the conditions under which equality holds. We also investigate the self-centeredness of lexicographic products and show, by a counterexample, that the lexicographic product of two self-centered digraphs need not be self-centered. Conditions under which the lexicographic product is self-centered are established. As consequences, explicit expressions for the eccentric connectivity index are obtained for these classes of lexicographic products.
}



\maketitle

\section{Introduction}

The \emph{eccentric connectivity index} of a simple graph, introduced by Sharma et al.~\cite{sharma1997eccentric}, is a distance--degree based topological index defined by
$
\xi^C(G)=\sum_{u\in V(G)}d_u\,ecc(u),
$
where $d_u$ and $ecc(u)$ denote the degree and eccentricity of a vertex $u$ of the graph $G=(V,E)$, respectively. Since its introduction, the eccentric connectivity index has been extensively studied for various classes of graphs; see, for example,~\cite{alizadeh2020relation,dovslic2014eccentric,hauweele2019maximum,morgan2011eccentric,zhang2014maximal,zhang2012minimal,zhou2010eccentric}. Owing to its correlation with molecular properties, it has also been used as a molecular descriptor in QSAR and QSPR studies~\cite{dutt2010improved,idrees2019eccentricity,mansha2025eccentric}.

The behaviour of the eccentric connectivity index under graph operations and graph products has also received considerable attention. In particular, Došlić and Saheli~\cite{dovslic2014eccentric} studied the eccentric connectivity index of lexicographic products of graphs and obtained an explicit expression for the eccentric connectivity index of $G_1\circ G_2$.

For digraphs, the asymmetry of directed distance makes the study of distance-based invariants different from that of undirected graphs. Several distance-based indices~\cite{dankelmann2023wiener,knor2016digraphs} and degree-based indices~\cite{ganie2025bounds,monsalve2021vertex} have been considered in the directed setting. More recently, the eccentric connectivity index was extended to strongly connected digraphs in~\cite{chakooth2025eccentric} with respect to the maximum-distance metric
$
md(u,v)=\max\{\vec d(u,v),\vec d(v,u)\}.
$

The lexicographic product is not symmetric in its two factors. In $D_1\circ D_2$, each vertex of $D_1$ is replaced by a copy of $D_2$, while the arcs between different copies are determined by the arcs of $D_1$. Consequently, the two factors play different roles in determining the degree and distance structure of the product. The maximum distance and the corresponding $m$-eccentricity of vertices in lexicographic products of digraphs were studied in~\cite{changat2021lexicographic}. These results, together with the degree structure of the lexicographic product, provide the basis for studying its eccentric connectivity index in the directed setting.

The eccentric connectivity index of the lexicographic product
$D_1\circ D_2$ of nontrivial strongly connected digraphs
is investigated with respect to the maximum-distance metric.
A lower bound for the eccentric connectivity index of
$D_1\circ D_2$ is obtained in terms of parameters of the
factor digraphs, together with necessary and sufficient
conditions for attaining the bound.
The equality characterization extends the DDLE setting
considered in~\cite{changat2021lexicographic}, where
the DDLE property was introduced in the study of
boundary-type sets of lexicographic products of digraphs.
In particular, the present characterization shows that
the DDLE condition is sufficient, but not necessary, for
$
mecc_{D_1\circ D_2}(u,v)=mecc_{D_1}(u)
$
for every $(u,v)\in V(D_1\circ D_2)$.

The self-centeredness of the lexicographic product is also investigated. This is relevant to the present study since the eccentric connectivity index of a self-centered digraph can be determined directly from its common $m$-eccentricity and number of arcs. A counterexample shows that the lexicographic product of two self-centered digraphs need not be self-centered. Necessary and sufficient conditions for self-centeredness are obtained in several cases, together with sufficient conditions in others. The resulting cases also yield explicit expressions for the eccentric connectivity index of the corresponding lexicographic products.

\section{Preliminaries}\label{sec:prelim}

A digraph $D=(V,A)$ consists of a finite, nonempty
vertex set $V$ and an arc set $A$ whose elements are
ordered pairs of distinct vertices~\cite{bang2008digraphs}.
An arc $(u,v)$ is directed from $u$ to $v$, with $u$
and $v$ referred to as its tail and head, respectively.
The \emph{out-degree} of a vertex $u$, denoted by
$d_u^+$, is the number of arcs having $u$ as tail, whereas the \emph{in-degree} $d_u^-$
is the number of arcs having $u$ as head.
The degree of $u$ is taken to be
$d(u)=d_u^++d_u^-$.
A digraph $D$ is $r$-regular if
$d_u^+=d_u^-=r$ for every $u\in V(D)$.

A \textit{directed walk} (or diwalk) in $D$
is a sequence
$W=x_1a_1x_2a_2\cdots a_{k-1}x_k$,
where $a_i=(x_i,x_{i+1})$ for
$i=1,\ldots,k-1$. Its vertex sequence is written as
$x_1\rightarrow x_2\rightarrow\cdots
\rightarrow x_k$.
If all the vertices in the walk are distinct,
$W$ is called a \textit{directed path} (or dipath).
If $x_1=x_k$, the vertices
$x_1,\ldots,x_{k-1}$ are distinct, and $k\geq3$,
then $W$ is referred to as a \textit{directed cycle}
(or dicycle). For a detailed study,
see~\cite{bang2018classes}.

A digraph $D$ is said to be \textit{strongly connected}
(or strong) if, for every pair of distinct vertices
$u,v\in V(D)$, there exists a directed path
from $u$ to $v$. The length of a directed path is
the number of arcs it contains.
A shortest directed path from $u$ to $v$ is
called a directed geodesic, and its length is the
directed distance from $u$ to $v$, denoted by
$\vec d_D(u,v)$.

For a strongly connected digraph $D$, the
out-eccentricity and in-eccentricity of a vertex
$u\in V(D)$ are defined, respectively, as
$
ecc_D^+(u)=\max \{\vec d_D(u,v), v\in V(D) \}
$
and
$
ecc_D^-(u)=\max \{\vec d_D(v,u), {v\in V(D)}\}.
$

Since directed distances need not be finite in
a digraph that is not strongly connected, only
strongly connected digraphs are considered throughout
this paper. The maximum-distance metric introduced
by Chartrand and Tian~\cite{chartrand1997distance}
is defined by
$
md_D(u,v)=\max\{\vec d_D(u,v),\vec d_D(v,u)\}.
$

With respect to this metric, the
$m$-eccentricity of a vertex $u\in V(D)$ is
$
mecc_D(u)=\max_{v\in V(D)}md_D(u,v)
=\max\{ecc_D^+(u),ecc_D^-(u)\}.
$
The corresponding $m$-radius and $m$-diameter
of $D$ are given by
$
mrad(D)=\min_{u\in V(D)}mecc_D(u)
$
and
$
mdiam(D)=\max_{u\in V(D)}mecc_D(u),
$
respectively~\cite{chartrand1997distance}.
A digraph $D$ is called $k$-self-centered if
$mrad(D)=mdiam(D)=k$.

The eccentric connectivity index of a strongly
connected digraph $D$, with respect to the
maximum-distance metric, is defined
in~\cite{chakooth2025eccentric} as
$
\xi^C(D)=\frac12\sum_{u\in V(D)}
d_D(u)\,mecc_D(u).
$
Analogous to the total eccentricity of graphs
considered in~\cite{doslic2011eccentric},
the total $m$-eccentricity of a strongly connected
digraph $D$ is defined by
$
\zeta(D)=\sum_{u\in V(D)}mecc_D(u).
$

Following the well-connected vertex terminology
used for graphs in~\cite{doslic2011eccentric},
a vertex $u$ of a strongly connected digraph $D$
is called a \emph{well-connected vertex} if
$mecc_D(u)=1$.
%The number of well-connected vertices of $D$ is denoted by $w(D)$.

\section{Lexicographic products of Directed Graphs}
From \cite{hammack2018digraphs},
Let $D_1$ and $D_2$ be digraphs. The \emph{lexicographic product} of $D_1$ and $D_2$, denoted by $D_1\circ D_2$, is the digraph with vertex set
$
V(D_1\circ D_2)=V(D_1)\times V(D_2),
$
where $(u_i,v_r)(u_j,v_s)$ is an arc of $D_1\circ D_2$ if and only if either
$
u_iu_j\in A(D_1),
$
or
$
u_i=u_j
$
and
$
v_rv_s\in A(D_2)
$.

 For a vertex $u$ of a digraph $D$, let $\xi_D(u)$ denote the length of a shortest nontrivial directed cycle containing $u$, with $\xi_D(u)=\infty$ if no such directed cycle exists. This parameter is referred to as the \emph{dicycle distance} of $u$.
 
In what follows, both factors are assumed to be nontrivial strongly
connected digraphs.

Let $(u_i,v_r),(u_j,v_s)\in V(D_1\circ D_2)$. The directed distance in the lexicographic product is given by
$$
\vec d_{D_1\circ D_2}
\big((u_i,v_r),(u_j,v_s)\big)
=
\begin{cases}
\vec d_{D_1}(u_i,u_j),
& u_i\neq u_j,\\[2mm]
\min\{\xi_{D_1}(u_i),\vec d_{D_2}(v_r,v_s)\},
& u_i=u_j.
\end{cases}
$$
Consequently, with respect to the maximum distance,
$$
md_{D_1\circ D_2}
\big((u_i,v_r),(u_j,v_s)\big)
=
\begin{cases}
md_{D_1}(u_i,u_j),
& u_i\neq u_j,\\[2mm]
\min\{\xi_{D_1}(u_i),md_{D_2}(v_r,v_s)\},
& u_i=u_j.
\end{cases}
$$
Hence, the $m$-eccentricity of a vertex $(u_i,v_r)$ in $D_1\circ D_2$ is
$$
mecc_{D_1\circ D_2}(u_i,v_r)
=
\begin{cases}
\min\{mecc_{D_2}(v_r),2\},
& mecc_{D_1}(u_i)=1,\\[2mm]
\max\left\{
mecc_{D_1}(u_i),
\min\{\xi_{D_1}(u_i),mecc_{D_2}(v_r)\}
\right\},
& mecc_{D_1}(u_i)\geq2.
\end{cases}
$$

The following property of strongly connected digraphs will be useful in obtaining a special case of the equality condition for the lower bound established later.

\begin{definition}[Definition 1 of \cite{changat2021lexicographic}]\label{DDLE}
A strongly connected digraph $D$ is said to satisfy the \emph{dicycle distance less than eccentricity property}, or briefly the \emph{DDLE property}, if
$
mecc_D(x)>\xi_D(x)
$
for every $x\in V(D)$. A digraph satisfying the DDLE property is called a \emph{DDLE digraph}.
\end{definition}

Let $D_1$ and $D_2$ be digraphs with $|V(D_2)|=n_2$. From the definition of the lexicographic product \cite{hammack2018digraphs,dovslic2014eccentric}, the degree of $(u_i,v_r)\in V(D_1\circ D_2)$ is
$
d_{D_1\circ D_2}(u_i,v_r)
=
n_2d_{D_1}(u_i)+d_{D_2}(v_r).
$

\subsection{Self-centeredness of lexicographic products}
The eccentric connectivity index of a self-centered digraph can be determined directly from its number of arcs and its common $m$-eccentricity. Therefore, it is natural to investigate conditions under which the lexicographic product of two digraphs is self-centered. In particular, one may ask whether the lexicographic product of two self-centered digraphs is necessarily self-centered. As the following example \ref{lex.con.eg} shows, this need not be the case. This motivates the problem of determining sufficient or necessary and sufficient conditions under which $D_1\circ D_2$ is self-centered. In this section, we study the self-centeredness of the lexicographic product in terms of the $m$-eccentricities, $m$-radius, $m$-diameter, and dicycle distances of its factor digraphs. These results also yield explicit expressions for the eccentric connectivity index of the product in several cases.

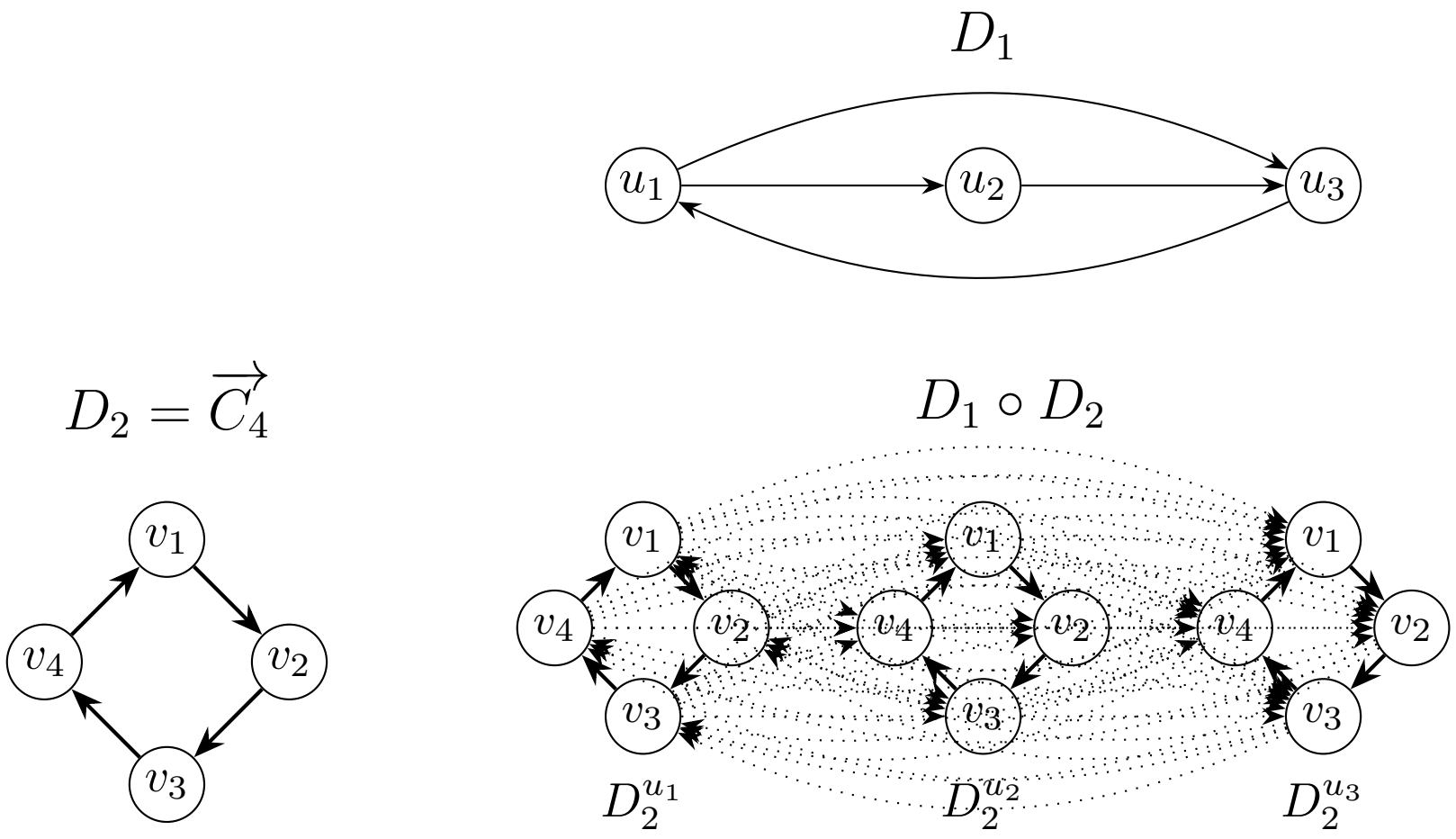
\begin{figure}[ht]
\centering

\begin{tikzpicture}[
    >=Stealth,
    vertex/.style={
        circle,
        draw,
        fill=white,
        minimum size=5.5mm,
        inner sep=1pt
    },
    intra/.style={->,thick},
    inter/.style={->,dotted,thin}
]

% D1 -- HORIZONTAL

\node at (6,8.5) {\large $D_1$};

\node[vertex] (u1) at (3.5,7.4) {$u_1$};
\node[vertex] (u2) at (6.0,7.4) {$u_2$};
\node[vertex] (u3) at (8.5,7.4) {$u_3$};

% u1 -> u2
\draw[->] (u1) -- (u2);

% u2 -> u3
\draw[->] (u2) -- (u3);

% u1 -> u3
\draw[->,bend left=25] (u1) to (u3);

% u3 -> u1
\draw[->,bend left=25] (u3) to (u1);

%========================================================
% D2 = directed C4 -- VERTICALLY
%========================================================

\node at (0,5.8) {\large $D_2=\overrightarrow{C_4}$};

\node[vertex] (v1) at (0,4.8) {$v_1$};
\node[vertex] (v2) at (0.9,3.9) {$v_2$};
\node[vertex] (v3) at (0,3.0) {$v_3$};
\node[vertex] (v4) at (-0.9,3.9) {$v_4$};

\draw[intra] (v1) -- (v2);
\draw[intra] (v2) -- (v3);
\draw[intra] (v3) -- (v4);
\draw[intra] (v4) -- (v1);

% PRODUCT D1 o D2

\node at (6.2,5.8) {\large $D_1\circ D_2$};

% COPY OF D2 CORRESPONDING TO u1

\node[vertex] (a1) at (3.5,4.8) {\scriptsize $v_1$};
\node[vertex] (a2) at (4.15,4.15) {\scriptsize $v_2$};
\node[vertex] (a3) at (3.5,3.5) {\scriptsize $v_3$};
\node[vertex] (a4) at (2.85,4.15) {\scriptsize $v_4$};

\draw[intra] (a1) -- (a2);
\draw[intra] (a2) -- (a3);
\draw[intra] (a3) -- (a4);
\draw[intra] (a4) -- (a1);

\node at (3.5,2.85) {$D_2^{u_1}$};

% COPY OF D2 CORRESPONDING TO u2

\node[vertex] (b1) at (6.0,4.8) {\scriptsize $v_1$};
\node[vertex] (b2) at (6.65,4.15) {\scriptsize $v_2$};
\node[vertex] (b3) at (6.0,3.5) {\scriptsize $v_3$};
\node[vertex] (b4) at (5.35,4.15) {\scriptsize $v_4$};

\draw[intra] (b1) -- (b2);
\draw[intra] (b2) -- (b3);
\draw[intra] (b3) -- (b4);
\draw[intra] (b4) -- (b1);

\node at (6.0,2.85) {$D_2^{u_2}$};

% COPY OF D2 CORRESPONDING TO u3

\node[vertex] (c1) at (8.5,4.8) {\scriptsize $v_1$};
\node[vertex] (c2) at (9.15,4.15) {\scriptsize $v_2$};
\node[vertex] (c3) at (8.5,3.5) {\scriptsize $v_3$};
\node[vertex] (c4) at (7.85,4.15) {\scriptsize $v_4$};

\draw[intra] (c1) -- (c2);
\draw[intra] (c2) -- (c3);
\draw[intra] (c3) -- (c4);
\draw[intra] (c4) -- (c1);

\node at (8.5,2.85) {$D_2^{u_3}$};

% INTER-COPY ARCS
%
% Every arc ui -> uj of D1 gives all 16 arcs
% from the copy corresponding to ui to the copy
% corresponding to uj.
%========================================================

%--------------------------------------------------------
% u1 -> u2 : STRAIGHT
%--------------------------------------------------------

\foreach \i in {1,...,4}{
    \foreach \j in {1,...,4}{
        \draw[inter] (a\i) -- (b\j);
    }
}

%--------------------------------------------------------
% u2 -> u3 : STRAIGHT
%--------------------------------------------------------

\foreach \i in {1,...,4}{
    \foreach \j in {1,...,4}{
        \draw[inter] (b\i) -- (c\j);
    }
}

%--------------------------------------------------------
% u1 -> u3 : BEND LEFT = 25
% Same bend as u1 -> u3 in D1
%--------------------------------------------------------

\foreach \i in {1,...,4}{
    \foreach \j in {1,...,4}{
        \draw[inter,bend left=25]
        (a\i) to (c\j);
    }
}

%--------------------------------------------------------
% u3 -> u1 : BEND LEFT = 25
% Same bend as u3 -> u1 in D1
%--------------------------------------------------------

\foreach \i in {1,...,4}{
    \foreach \j in {1,...,4}{
        \draw[inter,bend left=25]
        (c\i) to (a\j);
    }
}

\end{tikzpicture}

\caption{The digraphs $D_1$, $D_2=\overrightarrow{C_4}$ and their
lexicographic product $D_1\circ D_2$. Solid arcs represent the arcs
within each copy of $D_2$, while dotted arcs represent the arcs
between different copies induced by the arcs of $D_1$.}

\label{fig:lex-counterexample1}

\end{figure}

\begin{example}\label{lex.con.eg}
Consider the strongly connected digraphs $D_1$ and $D_2$ shown in Fig.~\ref{fig:lex-counterexample1}
we have
$
mecc_{D_1}(u_1)=mecc_{D_1}(u_2)=mecc_{D_1}(u_3)=2,
$
and hence $D_1$ is $2$-self-centered. Moreover, the dicycle distances are
$
\xi_{D_1}(u_1)=\xi_{D_1}(u_3)=2,
\xi_{D_1}(u_2)=3.
$
Also, $D_2=\overrightarrow{C_4}$ is $3$-self-centered, that is,
$
mecc_{D_2}(v_r)=3.
$
Therefore, for every $r=1,2,3,4$,
\begin{align*}
mecc_{D_1\circ D_2}(u_i,v_r)
&=\max\left\{
2,\min\{\xi_{D_1}(u_i),3\}
\right\}
=
\begin{cases}
2, & i=1,3,\\
3, & i=2.
\end{cases}
\end{align*}
Thus, although both $D_1$ and $D_2$ are self-centered, $D_1\circ D_2$ need not be self-centered.
\end{example}

\begin{theorem}\label{lexico-1-2-self-centered}
Let $D_1$ and $D_2$ be strongly connected digraphs, and suppose that $D_1$ is $1$-self-centered. Then:
\begin{enumerate}
\item $D_1\circ D_2$ is $1$-self-centered if and only if $D_2$ is $1$-self-centered;
\item $D_1\circ D_2$ is $2$-self-centered if and only if $mrad(D_2)\geq2$.
\end{enumerate}
\end{theorem}

\begin{proof}
Since $D_1$ is $1$-self-centered,
$
mecc_{D_1}(u_i)=1
$
for every $u_i\in V(D_1)$. So
$
mecc_{D_1\circ D_2}(u_i,v_r)
=
\min\{mecc_{D_2}(v_r),2\}.
$

Therefore, $D_1\circ D_2$ is $1$-self-centered if and only if
$
\min\{mecc_{D_2}(v_r),2\}=1
$
for every $v_r\in V(D_2)$ if and only if
$
mecc_{D_2}(v_r)=1
$
for every $v_r\in V(D_2)$, that is, if and only if $D_2$ is $1$-self-centered.

Similarly, $D_1\circ D_2$ is $2$-self-centered if and only if
$
\min\{mecc_{D_2}(v_r),2\}=2
$
for every $v_r\in V(D_2)$. This holds if and only if
$
mecc_{D_2}(v_r)\geq2
$
for every $v_r\in V(D_2)$, which is equivalent to
$
mrad(D_2)\geq2.
$
\end{proof}

\begin{theorem}\label{lexico-k-self-centered}
Let $D_1$ and $D_2$ be strongly connected digraphs, and let $D_1$ be $k$-self-centered with $k\geq2$. Then $D_1\circ D_2$ is $k$-self-centered if and only if either
$
\xi_{D_1}(u_i)\leq k$ for every $u_i\in V(D_1),$
or
$
mdiam(D_2)\leq k.
$
\end{theorem}

\begin{proof}
Since $D_1$ is $k$-self-centered,
$
mecc_{D_1}(u_i)=k
$
for every $u_i\in V(D_1)$. Since $k\geq2$,
$
mecc_{D_1\circ D_2}(u_i,v_r)
=
\max\left\{
k,\min\{\xi_{D_1}(u_i),mecc_{D_2}(v_r)\}
\right\}.
$
Thus, $D_1\circ D_2$ is $k$-self-centered if and only if
$
\min\{\xi_{D_1}(u_i),mecc_{D_2}(v_r)\}\leq k
$
for every $u_i\in V(D_1)$ and $v_r\in V(D_2)$.

If $\xi_{D_1}(u_i)\leq k$ for every $u_i$, then the above inequality holds for every $(u_i,v_r)$. Similarly, if $mdiam(D_2)\leq k$, then
$
mecc_{D_2}(v_r)\leq k
$
for every $v_r$, and the inequality again holds. Hence, in either case, $D_1\circ D_2$ is $k$-self-centered.

Conversely, suppose that neither condition holds. Then there exist $u_i\in V(D_1)$ and $v_r\in V(D_2)$ such that
$
\xi_{D_1}(u_i)>k
\qquad\text{and}\qquad
mecc_{D_2}(v_r)>k.
$
Thus
$
\min\{\xi_{D_1}(u_i),mecc_{D_2}(v_r)\}>k,
$
and consequently
$
mecc_{D_1\circ D_2}(u_i,v_r)>k.
$
Therefore, $D_1\circ D_2$ is not $k$-self-centered.
\end{proof}

\begin{theorem}\label{lexico-p-self-centered}
Let $D_1$ and $D_2$ be strongly connected digraphs, and let $D_2$ be $p$-self-centered with $p>2$. Suppose that $D_1$ has no well-connected vertex. Then $D_1\circ D_2$ is $p$-self-centered if and only if either
$mecc_{D_1}(u)= p$ or $ mecc_{D_1}(u) <p$ and
$\xi_{D_1}(u)\geq p$
for every $u\in V(D_1)$.
\end{theorem}

\begin{proof}
Since $D_2$ is $p$-self-centered,
$
mecc_{D_2}(v)=p
$
for every $v\in V(D_2)$. Since $D_1$ has no well-connected vertex,
$
mecc_{D_1}(u)\geq2
$
for every $u\in V(D_1)$. Therefore,
$
mecc_{D_1\circ D_2}(u,v)
=
\max\left\{
mecc_{D_1}(u),
\min\{\xi_{D_1}(u),p\}
\right\}.
$

Suppose first that $D_1\circ D_2$ is $p$-self-centered. Then
$
\max\left\{
mecc_{D_1}(u),
\min\{\xi_{D_1}(u),p\}
\right\}
=p
$
for every $u\in V(D_1)$. Hence
$
mecc_{D_1}(u)\leq p.
$
Moreover, if $mecc_{D_1}(u)<p$, then necessarily
$
\min\{\xi_{D_1}(u),p\}=p,
$
and hence
$
\xi_{D_1}(u)\geq p.
$
Thus, for every $u\in V(D_1)$,
$
mecc_{D_1}(u)=p
\quad\text{or}\quad
\xi_{D_1}(u)\geq p.
$

Conversely, suppose that
$
mecc_{D_1}(u)\leq p
$
and
$
mecc_{D_1}(u)=p
\quad\text{or}\quad
\xi_{D_1}(u)\geq p
$
for every $u\in V(D_1)$. If $mecc_{D_1}(u)=p$, then
$
mecc_{D_1\circ D_2}(u,v)
=
\max\left\{
p,\min\{\xi_{D_1}(u),p\}
\right\}
=p.
$
If $mecc_{D_1}(u)<p$, then $\xi_{D_1}(u)\geq p$, and hence
$
\min\{\xi_{D_1}(u),p\}=p.
$
Therefore,
$
mecc_{D_1\circ D_2}(u,v)
=
\max\{mecc_{D_1}(u),p\}
=p.
$
Thus
$
mecc_{D_1\circ D_2}(u,v)=p
$
for every $(u,v)\in V(D_1\circ D_2)$, and hence $D_1\circ D_2$ is $p$-self-centered.
\end{proof}

\begin{corollary}\label{cor:lexico-p-self-centered}
Let $D_1$ and $D_2$ be strongly connected
digraphs, and let $D_2$ be $p$-self-centered
with $p>2$. Suppose that $2\leq mecc_{D_1}(u)\leq p$
and $\xi_{D_1}(u)\geq p$
for every $u\in V(D_1)$. Then $D_1\circ D_2$ is $p$-self-centered.
\end{corollary}

\begin{proof}
Since $mecc_{D_1}(u)\geq2$, $D_1$ has no
well-connected vertex. Moreover,
$
mecc_{D_1}(u)\leq p
$
and
$
\xi_{D_1}(u)\geq p
$
for every $u\in V(D_1)$.
Hence, by Theorem~\ref{lexico-p-self-centered},
$D_1\circ D_2$ is $p$-self-centered.
\end{proof}

\begin{corollary}\label{DDLE-self-centered}
Let $D_1$ and $D_2$ be strongly connected digraphs. If $D_1$ is a $k$-self-centered DDLE digraph with $k\geq2$, then $D_1\circ D_2$ is $k$-self-centered.
\end{corollary}

\begin{proof}
Since $D_1$ is $k$-self-centered,
$
mecc_{D_1}(u_i)=k
$
for every $u_i\in V(D_1)$. Moreover, since $D_1$ satisfies the DDLE property,
$
mecc_{D_1}(u_i)>\xi_{D_1}(u_i),
$
and hence
$
\xi_{D_1}(u_i)<k
$
for every $u_i\in V(D_1)$. Therefore, by Theorem~\ref{lexico-k-self-centered}, $D_1\circ D_2$ is $k$-self-centered.
\end{proof}

\begin{remark}
The DDLE condition is a sufficient, but not necessary, condition for
$
mecc_{D_1\circ D_2}(u,v)=mecc_{D_1}(u)
$
for every $(u,v)\in V(D_1\circ D_2)$. Indeed, when $D_1$ has no well-connected vertex, Theorem~\ref{thm:lex-lower-bound} shows that this equality holds if and only if
$
\min\{\xi_{D_1}(u),mdiam(D_2)\}\leq mecc_{D_1}(u)
$
for every $u\in V(D_1)$. Thus, the DDLE condition
$
\xi_{D_1}(u)<mecc_{D_1}(u)
$
is a special case of the more general equality condition obtained here.
\end{remark}

\section{Eccentric connectivity index of lexicographic product of strongly connected digraphs}\label{sec:ecid_lex}
The eccentric connectivity index of the lexicographic
product of strongly connected digraphs is considered
in this section. The following result gives an exact
expression when the product is self-centered.

\begin{theorem}\label{cor:self-centered-lex-eci}
Let $D_1$ and $D_2$ be strongly connected digraphs with $n_1,n_2$ vertices and $a_1,a_2$ arcs respectively. If the lexicographic product
$D_1\circ D_2$ is $k$-self-centered, then
$$
\xi^C(D_1\circ D_2)
=
k\left(a_1n_2^2+n_1a_2\right).
$$
\end{theorem}

\begin{proof}
Since $D_1\circ D_2$ is $k$-self-centered,
$
mecc_{D_1\circ D_2}(u_i,v_r)=k
$
for every $(u_i,v_r)\in V(D_1\circ D_2)$ and number of arcs in $D_1\circ D_2$ is $a_1n_2^2+n_1a_2$. Hence
$$
\begin{aligned}
\xi^C(D_1\circ D_2)
&=
\frac{1}{2}
\sum_{(u_i,v_r)\in V(D_1\circ D_2)}
d_{D_1\circ D_2}(u_i,v_r)
\,mecc_{D_1\circ D_2}(u_i,v_r)
=
k\left(a_1n_2^2+n_1a_2\right).
\end{aligned}
$$
\end{proof}

\begin{theorem}\label{thm:lex-lower-bound}
Let $D_1$ and $D_2$ be nontrivial strongly connected digraphs with  $n_1,n_2$ vertices and $a_1,a_2$ arcs respectively. Then
$$
\xi^C(D_1\circ D_2)
\geq
n_2^2\xi^C(D_1)+a_2\zeta(D_1).
$$ Moreover, equality holds if and only if one of the following conditions is satisfied:
\begin{enumerate}
    \item $D_2$ is $1$-self-centered;
    \item $D_1$ has no well-connected vertex and
    $\min\{\xi_{D_1}(u),mdiam(D_2)\}\leq mecc_{D_1}(u)$
    for every $u\in V(D_1)$.
\end{enumerate}
\end{theorem}

\begin{proof}
For every $(u,v)\in V(D_1\circ D_2)$,
$
mecc_{D_1\circ D_2}(u,v)\geq mecc_{D_1}(u).
$
Also,
$
d_{D_1\circ D_2}(u,v)=n_2d_{D_1}(u)+d_{D_2}(v).
$
Therefore,
\begin{align*}
\xi^C(D_1\circ D_2)
&=
\frac{1}{2}
\sum_{u\in V(D_1)}
\sum_{v\in V(D_2)}
d_{D_1\circ D_2}(u,v)
mecc_{D_1\circ D_2}(u,v)\\
&\geq
\frac{1}{2}
\sum_{u\in V(D_1)}
\sum_{v\in V(D_2)}
\left[n_2d_{D_1}(u)+d_{D_2}(v)\right]
mecc_{D_1}(u)\\
&=
\frac{n_2^2}{2}
\sum_{u\in V(D_1)}
d_{D_1}(u)mecc_{D_1}(u)
+
\frac12
\left(\sum_{v\in V(D_2)}d_{D_2}(v)\right)
\left(\sum_{u\in V(D_1)}mecc_{D_1}(u)\right)\\
&=
n_2^2\xi^C(D_1)+a_2\zeta(D_1).
\end{align*}

Since $D_1$ and $D_2$ are nontrivial strongly connected digraphs, all the degree terms occurring in the above sum are positive. Hence equality holds if and only if
$
mecc_{D_1\circ D_2}(u,v)=mecc_{D_1}(u)
$
for every $(u,v)\in V(D_1\circ D_2)$.

Suppose first that $D_1$ has a well-connected vertex $u$, so that
$
mecc_{D_1}(u)=1.
$
For such a vertex,
$
mecc_{D_1\circ D_2}(u,v)
=
\min\{mecc_{D_2}(v),2\}.
$
Hence
$
mecc_{D_1\circ D_2}(u,v)=mecc_{D_1}(u)=1
$
for every $v\in V(D_2)$ if and only if
$
mecc_{D_2}(v)=1
$
for every $v\in V(D_2)$, that is, if and only if $D_2$ is $1$-self-centered.

Conversely, suppose that $D_2$ is $1$-self-centered. If $u\in V(D_1)$ is well-connected, then
$
mecc_{D_1\circ D_2}(u,v)
=
\min\{mecc_{D_2}(v),2\}=1
=
mecc_{D_1}(u).
$
For every $u\in V(D_1)$ with $mecc_{D_1}(u)\geq2$,
$
\min\{\xi_{D_1}(u),mecc_{D_2}(v)\}=1\leq mecc_{D_1}(u),
$
and therefore
$
mecc_{D_1\circ D_2}(u,v)=mecc_{D_1}(u).
$
Thus condition $(1)$ yields equality.

Now suppose that $D_1$ has no well-connected vertex. Then
$
mecc_{D_1}(u)\geq2
$
for every $u\in V(D_1)$, and
$
mecc_{D_1\circ D_2}(u,v)
=
\max\left\{
mecc_{D_1}(u),
\min\{\xi_{D_1}(u),mecc_{D_2}(v)\}
\right\}.
$
Hence equality holds if and only if
$
\min\{\xi_{D_1}(u),mecc_{D_2}(v)\}
\leq mecc_{D_1}(u)
$
for every $u\in V(D_1)$ and $v\in V(D_2)$.
Since
$
\max_{v\in V(D_2)}mecc_{D_2}(v)=mdiam(D_2),
$
the above condition is equivalent to
$
\min\{\xi_{D_1}(u),mdiam(D_2)\}
\leq mecc_{D_1}(u)
$
for every $u\in V(D_1)$. Thus condition $(2)$ is necessary and sufficient when $D_1$ has no well-connected vertex.
Therefore, equality holds if and only if either $(1)$ or $(2)$ is satisfied.
\end{proof}

\begin{corollary}\label{DDLE-eci-centered}
Let $D_1$ and $D_2$ be nontrivial strongly connected digraphs with $n_1,n_2$ vertices and $a_1,a_2$ arcs, respectively. If $D_1$ is a DDLE digraph, then
$
\xi^C(D_1\circ D_2)
=
n_2^2\xi^C(D_1)+a_2\zeta(D_1).
$
\end{corollary}

\begin{proof}
Since $D_1$ is a DDLE digraph,
$
\xi_{D_1}(u)<mecc_{D_1}(u)
$
for every $u\in V(D_1)$. In particular, $D_1$ has no well-connected vertex, and
$
\min\{\xi_{D_1}(u),mdiam(D_2)\}
\leq \xi_{D_1}(u)
<
mecc_{D_1}(u)
$
for every $u\in V(D_1)$. Hence condition $(2)$ of Theorem~\ref{thm:lex-lower-bound} is satisfied, and therefore
$
\xi^C(D_1\circ D_2)
=
n_2^2\xi^C(D_1)+a_2\zeta(D_1).
$
\end{proof}

\section{Conclusion}

In this paper, we studied the eccentric connectivity index of the lexicographic product of strongly connected digraphs with respect to the metric maximum distance. We investigated the self-centeredness of $D_1\circ D_2$ and obtained necessary and sufficient conditions for the product to be self-centered in several cases. It was also shown that the lexicographic product of two self-centered digraphs need not be self-centered.

A lower bound for the eccentric connectivity index of $D_1\circ D_2$ was obtained in terms of parameters of the factor digraphs, together with necessary and sufficient conditions for attaining the bound. The equality characterization extends the DDLE setting considered in \cite{changat2019boundary} and shows that the DDLE condition is sufficient, but not necessary, for
$
mecc_{D_1\circ D_2}(u,v)=mecc_{D_1}(u)
$
for every $(u,v)\in V(D_1\circ D_2)$. In particular, when $D_1$ is a DDLE digraph, we obtain
$
\xi^C(D_1\circ D_2)
=
n_2^2\xi^C(D_1)+a_2\zeta(D_1).
$

The results presented here concern the lexicographic product of two strongly connected digraphs. It would be interesting to extend the study to iterated lexicographic products and to investigate whether analogous expressions, bounds, and characterizations of self-centeredness can be obtained for products of several digraphs.

\bibliography{ref}

\end{document}